\documentclass[12pt,reqno]{amsart}
\usepackage{amsfonts,amssymb,amsmath,mathtools,amsthm}
\usepackage{datetime}
\usepackage{xcolor}
\usepackage{enumerate}
\usepackage{multirow}
\usepackage{comment}
\usepackage{enumitem}

\definecolor{fgreen}{RGB}{44,144, 14}

\renewenvironment{proof}{{\bfseries Proof.}}{\qed}

\numberwithin{equation}{section} 
\newtheorem{theorem}{Theorem}[section] 
\newtheorem{proposition}[theorem]{Proposition} 
 
\newtheorem{lemma}[theorem]{Lemma} 
\everymath{\displaystyle}
\theoremstyle{definition}
\newtheorem{definition}[theorem]{Definition} 
\newtheorem{remark}[theorem]{Remark}

\newtheorem{question}[theorem]{Question}
\usepackage[backref, colorlinks=true,citecolor=cyan,  urlcolor=blue,linkcolor=blue]{hyperref}

\makeatletter
\@namedef{subjclassname@2020}{\textup{2020} Mathematics Subject Classification}
\makeatother

\begin{document}

\title[Quaternionic Schottky groups]{Limit sets and quotient manifolds of quaternionic Schottky groups}
\author[J. Ramdikpuia, S.  Dutta and Vanlalruatkimi]{Jonathan Ramdikpuia, Sandipan Dutta$^*$ and Vanlalruatkimi}
\thanks{$^*$Corresponding author}
\address{Department of Mathematics \& Computer Science, Mizoram University, Aizawl 796004, India}
\email{sandipandutta98@gmail.com, mzut330@mzu.edu.in}
\address{Department of Mathematics \& Computer Science, Mizoram University, Aizawl 796004, India}
\email{jonathanramdikpuia@gmail.com}
\address{Department of Mathematics \& Computer Science, Mizoram University, Aizawl 796004, India}
\email{aruatihmar39@gmail.com}


\date{}

\begin{abstract}
We construct Schottky groups $\Gamma$ of rank $r$ in $\operatorname{PGL}(2n+2,\mathbb H)$, acting on quaternionic projective space $\mathbb HP^{2n+1}$, generated by conjugates of a diagonal quaternionic loxodromic transformation. We prove that $\Gamma$ is free and that its limit set is a Cantor family of pairwise disjoint quaternionic projective $n$-planes, homeomorphic to $\mathbb HP^n\times\partial F_r$, which coincides with the Kulkarni limit set. The group acts freely, properly discontinuously and cocompactly on the complement $\Omega(\Gamma)$ of the limit set. We show that $\Omega(\Gamma)$ is simply connected and fibres smoothly over $\mathbb HP^n$, with fibre the complement of a Cantor set in $S^{4n+4}$. The quotient $\Omega(\Gamma)/\Gamma$ is a closed $(8n+4)$-manifold with fundamental group $F_r$; we compute its rational Betti numbers and show that its Euler characteristic is $2(n+1)(1-r)$. For $r=1$ the quotient fibres over $\mathbb HP^n$ with fibre $S^{4n+3}\times S^1$.
\end{abstract}

\maketitle

\section{Introduction}
\label{sec:1}

The study of discrete groups acting on geometric spaces is an important part of geometry and topology. Kleinian and Schottky groups provide a classical framework for studying domains of discontinuity, limit sets and quotient spaces \cite{Beardon,Maskit}. In higher dimensions, Nori \cite{Nori} constructed Schottky groups acting on complex projective spaces. Seade and Verjovsky \cite{SeadeVerjovsky} developed a systematic theory of complex Schottky groups acting on $\mathbb CP^{2n+1}$: these groups are generated by transformations that move pairwise disjoint projective $n$-planes, and their limit sets are Cantor families of projective $n$-planes. The general theory of complex Kleinian groups, including the Kulkarni limit set \cite{Kulkarni}, is developed in the monograph of Cano, Navarrete and Seade \cite{CNS}.
Seade and Verjovsky also remark that their construction can be adapted to quaternionic projective spaces of odd quaternionic dimension. The purpose of this paper is to carry out this adaptation in detail, with complete proofs, and to determine the topology of the resulting quotient manifolds.

In quaternionic geometry, discrete group actions and quaternionic projective transformations have been studied in connection with their dynamical properties and limit sets \cite{IJ,W,DuttaGongopadhyayMondal2023,DuttaGongopadhyayMondal2026a,DuttaGongopadhyayMondal2026b}. In particular, Kulkarni limit sets and equicontinuity regions of cyclic quaternionic projective groups were determined in \cite{DuttaGongopadhyayMondal2026a,DuttaGongopadhyayMondal2026b}. The present paper treats free, non-cyclic groups.

We note that the groups constructed below fit into the general framework of Anosov representations and their domains of discontinuity \cite{GuichardWienhard,KLP}. Our approach is explicit and self contained, we work directly with quaternionic Hermitian forms, canonical mirrors and the ping-pong dynamics. This yields concrete information on the limit set, on a fibration of the domain of discontinuity, and on the topology of the quotient.

\subsection{The construction}
Let $X=\mathbb HP^{2n+1}$ be quaternionic projective space, regarded as the projectivisation of the right quaternionic vector space
$$\mathbb H^{2n+2}=\mathbb H^{n+1}\oplus\mathbb H^{n+1}.$$
Matrices act on the left, and $\operatorname{PGL}(m,\mathbb H)=\operatorname{GL}(m,\mathbb H)/\mathbb R^*$, since $\mathbb R^*$ is the centre of $\operatorname{GL}(m,\mathbb H)$. We use homogeneous coordinates $[a:b]$, where $a,b\in\mathbb H^{n+1}$, and define
$$L_0=\{[a:b]\in X:b=0\},\quad M_0=\{[a:b]\in X:a=0\}.$$
Both $L_0$ and $M_0$ are quaternionic projective $n$-planes. For a real number $\mu>1$, consider the projective transformation
$$g_\mu=
\begin{bmatrix}
\mu I_{n+1}&0\\
0&\mu^{-1}I_{n+1}
\end{bmatrix}
\in\operatorname{PGL}(2n+2,\mathbb H).$$
It fixes $L_0$ and $M_0$ pointwise. Choose $2r$ pairwise disjoint quaternionic projective $n$-planes
$$L_1,M_1,\ldots,L_r,M_r\subset X,$$
called the \emph{core planes}. For each $j$, choose $A_j\in\operatorname{GL}(2n+2,\mathbb H)$ such that $A_j(L_0)=L_j$ and $A_j(M_0)=M_j$. Such an $A_j$ exists because $\widetilde L_j\oplus\widetilde M_j=\mathbb H^{2n+2}$. Set
$$\gamma_j=A_jg_\mu A_j^{-1},\qquad \Gamma=\langle\gamma_1,\ldots,\gamma_r\rangle.$$
Let $\partial F_r$ denote the space of infinite reduced words in $\mathcal S=\{\gamma_1^{\pm1},\ldots,\gamma_r^{\pm1}\}$, with the prefix topology. It is a Cantor set for $r\geq2$ and consists of two points for $r=1$.

For $s\in\mathcal S$, let $B(s)$ denote its canonical mirror domain (Section~\ref{sec:3}), and let $W$ be the complement of the interiors of all $2r$ mirror domains. We set
$$\Omega(\Gamma)=\bigcup_{\gamma\in\Gamma}\gamma(W),\qquad \Lambda(\Gamma)=X\setminus\Omega(\Gamma).$$

\begin{theorem}
\label{thm:main}
Fix the core planes $L_1,M_1,\ldots,L_r,M_r$ and the matrices $A_j$. There exists $\mu_0>1$ such that for every $\mu\geq\mu_0$ the following hold.
\begin{enumerate}[label=\textup{(\roman*)}]
\item \textup{(Freeness)} $\Gamma$ is a free group of rank $r$, freely generated by $\gamma_1,\ldots,\gamma_r$.
\item \textup{(Limiting planes)} Every infinite reduced word $s$ determines a quaternionic projective $n$-plane $P_s$. Distinct words determine disjoint planes, and the map $s\mapsto P_s$ is continuous.
\item \textup{(Limit set)} $\Lambda(\Gamma)=\coprod_{s\in\partial F_r}P_s$. It is compact, $\Gamma$-invariant, homeomorphic to $\mathbb HP^n\times\partial F_r$, and coincides with the Kulkarni limit set of $\Gamma$. Moreover, the equicontinuity region of $\Gamma$ is contained in $\Omega(\Gamma)$.
\item \textup{(Quotient)} $\Gamma$ acts freely, properly discontinuously and cocompactly on $\Omega(\Gamma)$, with fundamental domain $W$. The quotient $M_\Gamma=\Omega(\Gamma)/\Gamma$ is a closed, connected, orientable smooth manifold of dimension $8n+4$.
\item \textup{(Fibration of $\Omega$)} Let $P=L_1$, let $Q$ be an $n$-plane disjoint from $P$, and let $\pi$ be the projection from $P$ onto $Q$. Then $\pi|_{\Omega(\Gamma)}:\Omega(\Gamma)\to Q\cong\mathbb HP^n$ is a smooth fibre bundle whose fibre is diffeomorphic to $S^{4n+4}\setminus C$, where $C$ is homeomorphic to $\partial F_r$.
\item \textup{(Fundamental group)} $\Omega(\Gamma)$ is simply connected, and $\pi_1(M_\Gamma)\cong F_r$.
\item \textup{(Cohomology)} For $0\leq i\leq n$,
$$b_{4i}(M_\Gamma)=1,\quad b_{4i+1}(M_\Gamma)=r,\quad b_{4n+3+4i}(M_\Gamma)=r,\quad b_{4n+4+4i}(M_\Gamma)=1,$$
and all other rational Betti numbers vanish. In particular, $\chi(M_\Gamma)=2(n+1)(1-r)$.
\item \textup{(Rank one)} If $r=1$, then $M_\Gamma\cong\Sigma\times S^1$, where $\Sigma$ is an $S^{4n+3}$-bundle over $\mathbb HP^n$. In particular, $M_\Gamma$ is a smooth fibre bundle over $\mathbb HP^n$ with fibre $S^{4n+3}\times S^1$.
\end{enumerate}
\end{theorem}

Part (i) is Theorem~\ref{thm:freeness}. Part (ii) is Theorem~\ref{thm:limiting-plane} and Lemma~\ref{lem:disjointness-continuity}. Part (iii) is Theorems~\ref{thm:residual-limit-set} and~\ref{thm:kulkarni}, Proposition~\ref{prop:product-limit-set} and Proposition~\ref{prop:eq}. Part (iv) is Theorem~\ref{thm:tiling}, part (v) is Theorem~\ref{thm:fibration}, and part (vi) is Theorem~\ref{thm:simply-connected}. Part (vii) is Theorem~\ref{thm:betti}, and part (viii) is Proposition~\ref{prop:rank-one}.

\begin{remark}
\label{rem:fibration-question}
The fibration in (v) is not $\Gamma$-equivariant, so it does not descend to $M_\Gamma$. For $r\geq2$ and $n\geq1$, we do not know whether $M_\Gamma$ admits a fibre bundle structure over $\mathbb HP^n$ (Question~\ref{q:fibration}). By Theorem~\ref{thm:betti}, the Betti numbers of $M_\Gamma$ agree with those of $\mathbb HP^n\times\#^{\,r}(S^{4n+3}\times S^1)$. The Euler characteristic and the Betti numbers therefore give no obstruction.
\end{remark}

Seade and Verjovsky \cite{SeadeVerjovsky} construct complex Schottky groups and describe their limit sets. The general theory of Anosov representations \cite{GuichardWienhard,KLP} provides domains of proper discontinuity for large classes of discrete groups. The contributions of the present paper go beyond these in the following respects.
\begin{enumerate}[label=\textup{(\arabic*)}]
\item The construction and all proofs are carried out in the quaternionic setting, using quaternionic Hermitian forms and right quaternionic vector spaces. Every step, including the uniform contraction estimate on the Grassmannian (Lemma~\ref{lem:uniform-contraction}), is proved directly and with explicit control on the parameter $\mu$.
\item The limit set is identified with the Kulkarni limit set (Theorem~\ref{thm:kulkarni}). This extends the results of \cite{DuttaGongopadhyayMondal2026a} on cyclic quaternionic groups to free groups of arbitrary rank.
\item The domain of discontinuity is shown to fibre over $\mathbb HP^n$ (Theorem~\ref{thm:fibration}). The transversality needed for this is obtained from Sylvester's law of inertia for quaternionic Hermitian forms (Lemma~\ref{lem:fibre-mirror}).
\item The rational cohomology of the quotient manifold is computed completely (Theorem~\ref{thm:betti}), and the rank-one quotient is identified explicitly (Proposition~\ref{prop:rank-one}).
\item An explicit example in $\mathbb HP^3$, with non-commuting quaternionic entries, is given in Section~\ref{sec:example}.
\end{enumerate}

\subsection{Organization of the paper}
Section~\ref{sec:2} introduces quaternionic Hermitian forms and the canonical mirror domains. Section~\ref{sec:3} constructs the groups and proves freeness. Section~\ref{sec:4} establishes uniform contraction on the Grassmannian, constructs the limiting planes, identifies the limit set and the Kulkarni limit set, and proves that the translates of $W$ tile $\Omega(\Gamma)$. Section~\ref{sec:5} constructs the fibration of $\Omega(\Gamma)$ and proves simple connectivity. Section~\ref{sec:6} treats the topology of the quotient: the standard boundary pairing model, the rank-one case and the rational cohomology. Section~\ref{sec:example} gives an explicit example.

\section{Quaternionic Hermitian forms and canonical mirrors}
\label{sec:2}

\subsection{Quaternionic Hermitian forms}

Let $J$ be a nondegenerate quaternionic Hermitian matrix, so that $J^*=J$. We use the standard conjugate transpose convention for quaternionic matrices; see \cite{Zhang}. Define
$$\langle v,w\rangle_J=v^*Jw,\qquad \Phi_J(v)=v^*Jv.$$
Then $\Phi_J(v)$ is real, $\langle v,wq\rangle_J=\langle v,w\rangle_Jq$, and
$$\Phi_J(vq)=|q|^2\Phi_J(v),\qquad q\in\mathbb{H}.$$
Thus the sign of $\Phi_J$ and the null set
$$\Sigma_J=\{[v]\in\mathbb{H}P^{m-1}:\Phi_J(v)=0\}$$
are well defined on quaternionic projective space. A quaternionic Hermitian matrix is congruent to a real diagonal matrix \cite{Zhang}, so Sylvester's law of inertia holds and the signature of $J$ is well defined.

\begin{lemma}[Regularity, definiteness, and transversality]
\label{lem:hermitian}
Let $\Phi_J$ be a nondegenerate quaternionic Hermitian form on $\mathbb{H}^m$. Then:
\begin{enumerate}[label=\textup{(\alph*)}]
\item If $\Sigma_J\neq\varnothing$, then $\Sigma_J$ is a smooth closed real hypersurface of $\mathbb{H}P^{m-1}$.
\item If a quaternionic projective subspace $P$ is disjoint from $\Sigma_J$, then the restriction of $\Phi_J$ to the vector subspace defining $P$ is definite.
\item If the restriction of $\Phi_J$ to a quaternionic vector subspace $\widetilde K$ is nondegenerate, then the projective subspace $K=\mathbb P(\widetilde K)$ is transverse to $\Sigma_J$ at every point of intersection.
\end{enumerate}
\end{lemma}

\begin{proof}
For $v\in\mathbb{H}^m$, the differential of $\Phi_J$ at $v$ is
$$d\Phi_J|_v(w)=2\operatorname{Re}(v^*Jw).$$
Let $\widetilde K$ be a subspace on which $\Phi_J$ is nondegenerate; for (a), take $\widetilde K=\mathbb H^m$. Let $v\in\widetilde K$ be nonzero with $\Phi_J(v)=0$. By nondegeneracy there is $w\in\widetilde K$ with $q:=v^*Jw\neq0$. Then
$$\operatorname{Re}\bigl(v^*J(w\bar q)\bigr)=|q|^2>0.$$
Hence $0$ is a regular value of the restriction of $\Phi_J$ to the unit sphere of $\widetilde K$. This restriction is invariant under the action of the unit quaternions, so its zero set descends to a smooth hypersurface of $K$. For $\widetilde K=\mathbb H^m$ this proves (a). In general, the tangent space of $K\cap\Sigma_J$ in $K$ has codimension one, so $T_{[v]}K\not\subset T_{[v]}\Sigma_J$. Since $\Sigma_J$ is a hypersurface, this is transversality, which proves (c).

For (b), the complement of the origin in the vector subspace defining $P$ is connected, since its real dimension is at least four. As $\Phi_J$ has no zero there, its sign is constant, so the restriction is positive or negative definite.
\end{proof}

\subsection{The canonical domains}

For $\mu>1$, define
$$B^+=\{[a:b]:|a|\geq\mu|b|\},\qquad B^-=\{[a:b]:|b|\geq\mu|a|\}.$$
Their boundaries are
$$\Sigma^+=\{[a:b]:|a|^2-\mu^2|b|^2=0\},\qquad \Sigma^-=\{[a:b]:|b|^2-\mu^2|a|^2=0\}.$$
These are the null sets of the Hermitian forms $\Phi^+=|a|^2-\mu^2|b|^2$ and $\Phi^-=|b|^2-\mu^2|a|^2$, each of signature $(n+1,n+1)$, and $\operatorname{Int}B^\pm=\{\Phi^\pm>0\}$.

\begin{lemma}[Canonical mirror properties]
\label{lem:canonical}
\leavevmode
\begin{enumerate}[label=\textup{(\alph*)}]
\item $B^+$ and $B^-$ are disjoint, and
$$g_\mu(X\setminus B^-)=\operatorname{Int}(B^+),\qquad g_\mu(X\setminus \operatorname{Int}B^-)=B^+.$$
The same identities hold with $g_\mu^{-1}$ in place of $g_\mu$ and the roles of $B^+$ and $B^-$ interchanged.
\item The map $[a:b]\mapsto[a:0]$ makes $B^+$ a $D^{4n+4}$-bundle and $\Sigma^+$ an $S^{4n+3}$-bundle over $L_0\cong\mathbb HP^n$. Thus $B^+$ is a closed tubular neighbourhood of $L_0$, and $B^+\setminus L_0\cong\Sigma^+\times(0,1]$. The analogous statements hold for $B^-$ and $M_0$.
\item $g_\mu$ fixes $L_0$ and $M_0$ pointwise.
\item As $\mu\to\infty$, the sets $B^+=B^+(\mu)$ decrease to $L_0$, and the sets $B^-(\mu)$ decrease to $M_0$.
\end{enumerate}
\end{lemma}

\begin{proof}
(a) If $|a|\geq\mu|b|$ and $|b|\geq\mu|a|$, then $|a|\geq\mu^2|a|$, so $a=0$ and then $b=0$. Hence the domains are disjoint. The set $X\setminus B^-=\{|a|/|b|>\mu^{-1}\}$ (where $b=0$ is allowed) is mapped by $g_\mu$, which multiplies the ratio $|a|/|b|$ by $\mu^2$, onto $\{|a|/|b|>\mu\}=\operatorname{Int}B^+$. Taking closures gives the second identity. The statements for $g_\mu^{-1}$ follow in the same way.

(b) Over $[a_0:0]$, after normalising the first coordinate to $a_0$, the fibre of $B^+$ is $\{[a_0:b]:|b|\leq|a_0|/\mu\}$, a closed ball in $\mathbb H^{n+1}$. The map
$$[a:b]\longmapsto\Bigl(\bigl[a:b\,|a|/(\mu|b|)\bigr],\ \mu|b|/|a|\Bigr)$$
is a diffeomorphism $B^+\setminus L_0\to\Sigma^+\times(0,1]$.

(c) $g_\mu$ acts by a real scalar on each summand.

(d) $\bigcap_{\mu>1}B^+(\mu)=\{b=0\}=L_0$, and similarly for $B^-$.
\end{proof}

\begin{lemma}[Every point lies on a plane in a mirror]
\label{lem:graph}
Every point of $B^+$ lies on a quaternionic projective $n$-plane contained in $B^+$. More precisely, if $[a:b]\in B^+$, then
$$T(x)=b\,|a|^{-2}(a^*x),\quad x\in\mathbb{H}^{n+1},$$
is right quaternionic linear, satisfies $T(a)=b$, and has
$$\|T\|=\frac{|b|}{|a|}\leq\mu^{-1}.$$
Its graph
$$P_T=\{[x:T(x)]:x\ne0\}$$
contains $[a:b]$ and is contained in $B^+$. The analogous statement holds for $B^-$ after interchanging the two summands. Consequently, $B^\pm$ is the union of the $n$-planes it contains.
\end{lemma}

\begin{proof}
Right-linearity follows from $a^*(xq)=(a^*x)q$. Also,
$$T(a)=b|a|^{-2}a^*a=b.$$
The operator $T$ has rank at most one, and its norm is $|b|/|a|$. Consequently $|T(x)|\leq\mu^{-1}|x|$ for all $x$, so every point of its graph satisfies the defining inequality of $B^+$.
\end{proof}

\subsection{The Grassmannian}

Let
$$\mathrm{Gr}=\mathrm{Gr}_{n+1}(\mathbb{H}^{2n+2})$$
be the Grassmannian of quaternionic $(n+1)$-dimensional vector subspaces, equivalently the space of quaternionic projective $n$-planes in $X$. It is a compact manifold. Fix a Riemannian metric $d_{\mathrm{Gr}}$ on $\mathrm{Gr}$ and a Riemannian metric $d_X$ on $X$, and write $N_\varepsilon(A)$ for the open $\varepsilon$-neighbourhood of a set $A\subset X$. Let $d_H$ denote the Hausdorff distance between compact subsets of $X$, and put
$$\eta(t)=\sup\{d_H(P,P'):P,P'\in\mathrm{Gr},\ d_{\mathrm{Gr}}(P,P')\leq t\}.$$
Since the map $P\mapsto P$ from $\mathrm{Gr}$ to the space of compact subsets of $X$ is continuous and $\mathrm{Gr}$ is compact, $\eta$ is nondecreasing and $\eta(t)\to0$ as $t\to0$.

\section{Construction, ping-pong, and the fundamental region}
\label{sec:3}

For $1\leq j\leq r$, put
$$B_j^+=A_j(B^+),\qquad B_j^-=A_j(B^-),\qquad \Sigma_j^\pm=\partial B_j^\pm.$$
Let
$$\mathcal S=\{\gamma_1,\gamma_1^{-1},\ldots,\gamma_r,\gamma_r^{-1}\}.$$
For $s\in\mathcal S$, write $B(s)=B_j^+$ and $\operatorname{core}(s)=L_j$ if $s=\gamma_j$, and write $B(s)=B_j^-$ and $\operatorname{core}(s)=M_j$ if $s=\gamma_j^{-1}$. Define the compact fundamental region
$$W=X\setminus\bigcup_{s\in\mathcal S}\operatorname{Int}B(s).$$

\subsection{Disjointness}

\begin{lemma}
\label{lem:disjoint-mirrors}
Let $3\varepsilon_0>0$ be the minimum distance between distinct core planes. There is $\mu_1>1$, depending only on the core planes and the matrices $A_j$, such that for all $\mu\geq\mu_1$ and all $s\in\mathcal S$,
$$B(s)\subset N_{\varepsilon_0}(\operatorname{core}(s)).$$
In particular, the $2r$ domains $B_1^+,B_1^-,\ldots,B_r^+,B_r^-$ are pairwise disjoint, and any two of them are at distance at least $\varepsilon_0$.
\end{lemma}

\begin{proof}
By Lemma~\ref{lem:canonical}(d), as $\mu\to\infty$ the compact sets $A_j(B^\pm(\mu))$ decrease to $L_j$ and $M_j$, respectively. A decreasing family of compact sets is eventually contained in any open neighbourhood of its intersection.
\end{proof}

From now on we assume $\mu\geq\mu_1$. Conjugating Lemma~\ref{lem:canonical}(a) by $A_j$ gives
$$\gamma_j(X\setminus B_j^-)=\operatorname{Int}(B_j^+),\qquad \gamma_j^{-1}(X\setminus B_j^+)=\operatorname{Int}(B_j^-).$$
The set $W$ is a compact manifold whose boundary is the union of the $2r$ mirrors $\Sigma_j^\pm$, and $\operatorname{Int}W=X\setminus\bigcup_sB(s)\neq\varnothing$.

\subsection{Ping-pong and freeness}

\begin{lemma}[Ping-pong]
\label{lem:pingpong}
For every $s\in\mathcal S$,
$$s\bigl(X\setminus B(s^{-1})\bigr)=\operatorname{Int}B(s),\qquad s\bigl(X\setminus \operatorname{Int}B(s^{-1})\bigr)=B(s).$$
In particular, $s(B(t))\subset\operatorname{Int}B(s)$ whenever $t\neq s^{-1}$.
\end{lemma}

\begin{proof}
The identities are the conjugated canonical mapping properties above. If $t\neq s^{-1}$, then $B(t)\subset X\setminus B(s^{-1})$ by Lemma~\ref{lem:disjoint-mirrors}.
\end{proof}

For a nonempty reduced word $w=s_1\cdots s_k$, define
$$B(w)=s_1\cdots s_{k-1}B(s_k).$$
By Lemma~\ref{lem:pingpong}, $B(wt)\subset\operatorname{Int}B(w)$ whenever $wt$ is reduced, and $w(W)\subset B(w)$, since $s_k(W)\subset B(s_k)$.

\begin{theorem}[Freeness]
\label{thm:freeness}
The group $\Gamma=\langle\gamma_1,\ldots,\gamma_r\rangle$ is free of rank $r$. Moreover, $w(\operatorname{Int}W)\cap\operatorname{Int}W=\varnothing$ for every nonempty reduced word $w$.
\end{theorem}

\begin{proof}
Let $w=s_1\cdots s_k$ be a nonempty reduced word in $\mathcal S$. Then
$$w(\operatorname{Int}W)\subset w(W)\subset B(w)\subset B(s_1).$$
Since $\operatorname{Int}W$ is disjoint from $B(s_1)$, we get $w(\operatorname{Int}W)\cap\operatorname{Int}W=\varnothing$. Thus $w$ is not the identity, and the generators freely generate a free group of rank $r$.
\end{proof}

From now on we identify elements of $\Gamma$ with reduced words, and write $|w|$ for word length.

\begin{definition}
A \emph{locally finite fundamental tiling} of an open $\Gamma$-invariant set $\mathcal U\subset X$ by translates of $W$ means that
$$\mathcal U=\bigcup_{\gamma\in\Gamma}\gamma(W),$$
the interiors of distinct tiles are disjoint, and every compact subset of $\mathcal U$ meets only finitely many tiles.
\end{definition}

\begin{proposition}[Proper discontinuity from a fundamental tiling]
\label{prop:proper}
Suppose that the translates of $W$ form a locally finite fundamental tiling of an open set $\mathcal U$. Then the action $\Gamma\curvearrowright\mathcal U$ is properly discontinuous.
\end{proposition}

\begin{proof}
Let $K\subset\mathcal{U}$ be compact, and let $E_K\subset\Gamma$ be the finite set of labels of the tiles meeting $K$. Suppose $\gamma K\cap K\ne\varnothing$. Choose $x\in K$ with $\gamma x\in K$, and $u\in E_K$ with $x\in u(W)$. Then $\gamma x\in\gamma u(W)$, and since $\gamma x\in K$, we have $\gamma u\in E_K$. Hence $\gamma\in E_KE_K^{-1}$, which is a finite set.
\end{proof}

\section{Uniform contraction, limiting planes, and the limit set}
\label{sec:4}

\subsection{Uniform contraction on the Grassmannian}

For $s\in\mathcal S$, let
$$D(s)=\{P\in\operatorname{Gr}:P\subset B(s)\}.$$
These are nonempty compact subsets of the Grassmannian; for instance, $\operatorname{core}(s)\in D(s)$.

For $s=\gamma_j$, consider the graph chart
$$U_s=\{P\in\operatorname{Gr}:P\cap M_j=\varnothing\},\qquad P=A_j\{[x:T x]:x\in\mathbb H^{n+1}\},\quad T \in \operatorname{End}_{\mathbb H} (\mathbb H^{n+1}).$$
For $s=\gamma_j^{-1}$, use the chart
$$U_s=\{P\in\operatorname{Gr}:P\cap L_j=\varnothing\},\qquad P=A_j\{[T x:x]:x\in\mathbb H^{n+1}\}.$$
We denote these chart maps by $\phi_s:U_s\to\operatorname{End}_{\mathbb H}(\mathbb H^{n+1})$, and equip $\operatorname{End}_{\mathbb H}(\mathbb H^{n+1})$ with the operator norm. Each $\phi_s$ is a diffeomorphism onto $\operatorname{End}_{\mathbb H}(\mathbb H^{n+1})$. In either case, a direct computation gives
\begin{equation}\label{eq:chart}
\phi_s(sP)=\mu^{-2}\phi_s(P),\qquad P\in U_s.
\end{equation}
For example, $g_\mu\{[x:Tx]\}=\{[\mu x:\mu^{-1}Tx]\}=\{[x':\mu^{-2}Tx']\}$.

\begin{lemma}[Uniform Grassmannian contraction]
\label{lem:uniform-contraction}
There exist constants $\mu_2\geq\mu_1$ and $\lambda=\tfrac12$ such that, for every $\mu\geq\mu_2$ and every $s\in\mathcal S$, the following hold.
\begin{enumerate}[label=\textup{(\alph*)}]
\item $s$ maps $D(t)$ into $D(s)$ for every $t\neq s^{-1}$.
\item For all $P,P'\in\bigcup_{t\neq s^{-1}}D(t)$,
$$d_{\operatorname{Gr}}(sP,sP') \leq \lambda\, d_{\operatorname{Gr}}(P,P').$$
\end{enumerate}
\end{lemma}

\begin{proof}
Part (a) follows from Lemma~\ref{lem:pingpong}.

\emph{Step 1: a uniform bound in the graph coordinates.} Put
$$\mathcal K_s=\{P\in\operatorname{Gr}:\operatorname{dist}(P,\operatorname{core}(s^{-1}))\geq\varepsilon_0\}.$$
This is a compact subset of $U_s$, and it does not depend on $\mu$. Let
$$R=\max_{s\in\mathcal S}\ \sup_{P\in\mathcal K_s}\|\phi_s(P)\|<\infty.$$
If $P\in D(t)$ with $t\neq s^{-1}$, then $\operatorname{core}(t)\neq\operatorname{core}(s^{-1})$, so these two planes are at distance at least $3\varepsilon_0$. By Lemma~\ref{lem:disjoint-mirrors}, $P\subset B(t)\subset N_{\varepsilon_0}(\operatorname{core}(t))$, hence $\operatorname{dist}(P,\operatorname{core}(s^{-1}))>\varepsilon_0$. Thus $\bigcup_{t\neq s^{-1}}D(t)\subset\mathcal K_s$, and $\|\phi_s(P)\|\leq R$ on this set.

\emph{Step 2: comparison of metrics.} We claim that there is $C\geq1$, independent of $\mu$, such that
$$C^{-1}\|\phi_s(P)-\phi_s(P')\| \leq d_{\operatorname{Gr}}(P,P') \leq C\|\phi_s(P)-\phi_s(P')\|$$
whenever $\|\phi_s(P)\|,\|\phi_s(P')\|\leq R$.

For the upper bound, note that $\phi_s^{-1}$ is smooth and the ball $\{\|T\|\leq R\}$ is convex and compact. Integrating the derivative of $\phi_s^{-1}$ along segments shows that $\phi_s^{-1}$ is Lipschitz there.

For the lower bound, put $\mathcal B_\rho=\phi_s^{-1}(\{\|T\|\leq\rho\})$ and
$$\delta=\operatorname{dist}\bigl(\mathcal B_R,\operatorname{Gr}\setminus\phi_s^{-1}(\{\|T\|<2R\})\bigr)>0.$$
If $d_{\operatorname{Gr}}(P,P')\geq\delta$, then $\|\phi_s(P)-\phi_s(P')\|\leq2R\leq(2R/\delta)\,d_{\operatorname{Gr}}(P,P')$. If $d_{\operatorname{Gr}}(P,P')<\delta$, then a minimising geodesic from $P$ to $P'$ stays in $\mathcal B_{2R}$, where $\|d\phi_s\|$ is bounded. Integrating along this geodesic gives the bound.

\emph{Step 3: contraction.} Let $P,P'\in\bigcup_{t\neq s^{-1}}D(t)$. By \eqref{eq:chart}, the graph coordinates of $sP$ and $sP'$ have norm at most $\mu^{-2}R\leq R$. By Step~2,
$$\begin{aligned}
d_{\operatorname{Gr}}(sP,sP')
&\leq C\|\phi_s(sP)-\phi_s(sP')\|\\
&=C\mu^{-2}
\|\phi_s(P)-\phi_s(P')\|\\
&\leq C^2\mu^{-2}
d_{\operatorname{Gr}}(P,P').
\end{aligned}$$
Choose $\mu_2\geq\mu_1$ such that $C^2\mu_2^{-2}\leq\frac12$.
\end{proof}

\begin{remark}
The uniformity of the contraction constant is essential. It follows from the finiteness of the generating set, the separation of the core planes, and the uniform boundedness of the graph coordinates. The coordinate identity \eqref{eq:chart} alone would not give contraction with respect to the fixed metric $d_{\operatorname{Gr}}$.
\end{remark}

Let $s=s_1s_2\cdots\in\partial F_r$ be an infinite reduced word. Define
$$B_k(s)=s_1\cdots s_{k-1}B(s_k), \qquad D_k(s)=s_1\cdots s_{k-1}D(s_k).$$
By Lemma~\ref{lem:pingpong}, $B_{k+1}(s)\subset\operatorname{Int}B_k(s)$, and by Lemma~\ref{lem:uniform-contraction}(a) the families $D_k(s)$ are nested nonempty compact subsets of the Grassmannian.

\begin{lemma}[Shrinking of plane families]
\label{lem:shrinking-planes}
Let $\mu\geq\mu_2$. For every $s\in\partial F_r$ and every $k\geq1$,
$$\operatorname{diam}_{d_{\operatorname{Gr}}}D_k(s) \leq \lambda^{k-1}\operatorname{diam}(\operatorname{Gr}).$$
\end{lemma}

\begin{proof}
Let $P,Q\in D(s_k)$. For $i<k$, the planes $s_{i+1}\cdots s_{k-1}P$ and $s_{i+1}\cdots s_{k-1}Q$ lie in $D(s_{i+1})$, and $s_{i+1}\neq s_i^{-1}$. Applying Lemma~\ref{lem:uniform-contraction} successively, for $i=k-1,\ldots,1$, gives
$$d_{\operatorname{Gr}} (s_1\cdots s_{k-1}P,s_1\cdots s_{k-1}Q)
\leq \lambda^{k-1}d_{\operatorname{Gr}}(P,Q)\leq\lambda^{k-1}\operatorname{diam}(\operatorname{Gr}).$$
\end{proof}

\begin{theorem}[Limiting plane theorem]
\label{thm:limiting-plane}
Let $\mu\geq\mu_2$ and let $s=s_1s_2s_3\cdots$ be an infinite reduced word. There exists a unique quaternionic projective $n$-plane $P_s$ such that
$$\bigcap_{k=1}^{\infty}D_k(s)=\{P_s\}.$$
Moreover, $D_k(s)\to\{P_s\}$ in the Hausdorff topology of the Grassmannian, $B_k(s)\to P_s$ in the Hausdorff topology of $X$, and
$$\bigcap_{k=1}^{\infty}B_k(s)=P_s.$$
More precisely, uniformly in $s$,
\begin{equation}\label{eq:uniform-shrinking}
\sup_{x\in B_k(s)}\operatorname{dist}(x,P_s)\leq\eta\bigl(\lambda^{k-1}\operatorname{diam}(\operatorname{Gr})\bigr).
\end{equation}
\end{theorem}

\begin{proof}
The sets $D_k(s)$ are nonempty, compact and nested. By Lemma~\ref{lem:shrinking-planes}, their diameters tend to zero. By the Cantor intersection theorem, $\bigcap_kD_k(s)=\{P_s\}$ for a unique plane $P_s$, and $D_k(s)\to\{P_s\}$ in the Hausdorff topology.

By Lemma~\ref{lem:graph}, transported by the prefix $s_1\cdots s_{k-1}$, we have
$$B_k(s)=\bigcup_{P\in D_k(s)}P.$$
In particular, $P_s\subset B_k(s)$ for every $k$. Every $x\in B_k(s)$ lies on some $P\in D_k(s)$, and $d_{\operatorname{Gr}}(P,P_s)\leq\lambda^{k-1}\operatorname{diam}(\operatorname{Gr})$. This proves \eqref{eq:uniform-shrinking}. Together with $P_s\subset B_k(s)$, it gives $B_k(s)\to P_s$ in the Hausdorff topology. Finally, the sets $B_k(s)$ are nested and compact, so their intersection is their Hausdorff limit $P_s$.
\end{proof}

\begin{lemma}[Disjointness and continuity of limiting planes]
\label{lem:disjointness-continuity}
Let $\mu\geq\mu_2$. If $s,t\in\partial F_r$ are distinct, then $P_s\cap P_t=\varnothing$. Furthermore, the map
$$\Phi:\partial F_r\longrightarrow\operatorname{Gr}, \qquad \Phi(s)=P_s,$$
is continuous.
\end{lemma}

\begin{proof}
Let $m$ be the first index with $s_m\neq t_m$, and let $u=s_1\cdots s_{m-1}$ be the common prefix. Then $P_s\subset uB(s_m)$ and $P_t\subset uB(t_m)$. Since $B(s_m)\cap B(t_m)=\varnothing$ and $u$ is a bijection, $P_s\cap P_t=\varnothing$.

If $s$ and $t$ have the same first $k$ letters, then $P_s,P_t\in D_k(s)$, so
$$d_{\operatorname{Gr}}(P_s,P_t)\leq\lambda^{k-1}\operatorname{diam}(\operatorname{Gr}).$$
This proves continuity in the prefix topology.
\end{proof}

\subsection{Finite-level decomposition and the limit set}

For each integer $k\geq0$, put
$$R_k=\bigcup_{\substack{w\text{ reduced}\\|w|=k+1}}B(w),\qquad F_k=\bigcup_{\substack{v\text{ reduced}\\|v|\leq k}}v(W).$$

\begin{lemma}[Finite-level decomposition]
\label{lem:finite-level}
For every $k\geq0$:
\begin{enumerate}[label=\textup{(\roman*)}]
\item $X=F_k\cup R_k$;
\item the domains $B(w)$ with $|w|=k+1$ are pairwise disjoint, and $R_{k+1}\subset\operatorname{Int}R_k$;
\item if $|v|<|w|$, then $v(W)\cap\operatorname{Int}B(w)=\varnothing$; in particular, $F_k\cap\operatorname{Int}R_k=\varnothing$;
\item $F_k=X\setminus\operatorname{Int}R_k$ is a compact manifold with boundary $\coprod_{|w|=k+1}\partial B(w)$, and $F_k\subset\operatorname{Int}F_{k+1}$.
\end{enumerate}
\end{lemma}

\begin{proof}
(i) Since $X=W\cup\bigcup_s\operatorname{Int}B(s)$, we have $X=F_0\cup R_0$. Next, for each $s\in\mathcal S$,
$$X\setminus\operatorname{Int}B(s^{-1})\subset W\cup\bigcup_{t\neq s^{-1}}B(t).$$
Applying $s$ and Lemma~\ref{lem:pingpong} gives
$$B(s)\subset s(W)\cup\bigcup_{t\neq s^{-1}}s(B(t)).$$
Applying a prefix, $B(w)\subset w(W)\cup\bigcup_tB(wt)$, where $t$ ranges over the letters for which $wt$ is reduced. Statement (i) now follows by induction on $k$.

(ii) Let $w\neq w'$ be of the same length, with longest common prefix $u$. Then $B(w)\subset u(B(t))$ and $B(w')\subset u(B(t'))$ for distinct letters $t\neq t'$, and these sets are disjoint. The inclusion $R_{k+1}\subset\operatorname{Int}R_k$ follows from $B(wt)\subset\operatorname{Int}B(w)$.

(iii) Let $u$ be the longest common prefix of $v$ and $w$. If $u=v$, write $w=vtw''$. Then $\operatorname{Int}B(w)\subset v(\operatorname{Int}B(t))$, which is disjoint from $v(W)$. Otherwise $v=utv'$ and $w=ut'w'$ with $t\neq t'$. Then $v(W)\subset u(B(t))$ and $B(w)\subset u(B(t'))$, and these sets are disjoint.

(iv) By (i), $X\setminus\operatorname{Int}R_k\subset F_k$. Conversely, $F_k\cap\operatorname{Int}R_k=\varnothing$ by (iii). Hence $F_k=X\setminus\operatorname{Int}R_k$. This is the complement of finitely many disjoint open domains with smooth boundary, so it is a compact manifold with boundary as stated. Finally, $F_k=X\setminus\operatorname{Int}R_k\subset X\setminus R_{k+1}\subset\operatorname{Int}F_{k+1}$ by (ii).
\end{proof}

\begin{theorem}[The limit set]
\label{thm:residual-limit-set}
Let $\mu\geq\mu_2$. Then
$$\Lambda(\Gamma)=X\setminus\Omega(\Gamma)=\coprod_{s\in\partial F_r}P_s=\bigcap_{k=0}^{\infty}R_k.$$
In particular, $\Lambda(\Gamma)$ is compact and $\Gamma$-invariant, $\Omega(\Gamma)$ is open, dense and $\Gamma$-invariant, and the limiting planes are pairwise disjoint.
\end{theorem}

\begin{proof}
First, $\coprod_sP_s\subset\Lambda(\Gamma)$. Indeed, let $x\in P_s$ and $v\in\Gamma$ with $|v|=k$. Then
$$x\in B_{k+2}(s)\subset\operatorname{Int}B_{k+1}(s)=\operatorname{Int}B(s_1\cdots s_{k+1}),$$
and this set is disjoint from $v(W)$ by Lemma~\ref{lem:finite-level}(iii). Hence $x\notin\Omega(\Gamma)$.

Second, $\Lambda(\Gamma)\subset\bigcap_kR_k$. This holds because $X\setminus\Omega(\Gamma)\subset X\setminus F_k\subset R_k$ for every $k$, by Lemma~\ref{lem:finite-level}(i).

Third, $\bigcap_kR_k\subset\coprod_sP_s$. Let $x\in\bigcap_kR_k$. By Lemma~\ref{lem:finite-level}(ii), for every $k$ there is a unique reduced word $w_k$ of length $k+1$ with $x\in B(w_k)$. By nesting and uniqueness, $w_k$ is a prefix of $w_{k+1}$. These words define $s\in\partial F_r$ with $x\in\bigcap_kB_k(s)=P_s$, by Theorem~\ref{thm:limiting-plane}.

Hence all the sets coincide. Being an intersection of closed sets, $\Lambda(\Gamma)$ is closed, so $\Omega(\Gamma)$ is open. The set $\Omega(\Gamma)$ is $\Gamma$-invariant by definition. It is dense because every $B_k(s)$ contains points of $s_1\cdots s_{k-1}(\partial B(s_k))\subset\Omega(\Gamma)$, and $B_k(s)$ shrinks to $P_s$. Disjointness of the limiting planes is Lemma~\ref{lem:disjointness-continuity}.
\end{proof}

\subsection{Product structure of the limit set}

\begin{proposition}[Product structure]
\label{prop:product-limit-set}
There is $\mu_0\geq\mu_2$ such that, for $\mu\geq\mu_0$,
$$\Lambda(\Gamma) \cong \mathbb H P^n\times\partial F_r.$$
\end{proposition}

\begin{proof}
For a fixed $n$-plane $C$, the planes meeting $C$ form a closed nowhere dense subset of $\operatorname{Gr}$. Hence there is a quaternionic projective $n$-plane $P^*$ disjoint from all $2r$ core planes. Let $\varepsilon_*>0$ be its distance from their union. Using Lemma~\ref{lem:canonical}(d), choose $\mu_0\geq\mu_2$ such that $B(t)\subset N_{\varepsilon_*/2}(\operatorname{core}(t))$ for all $t\in\mathcal S$ and $\mu\geq\mu_0$. Then $P^*\cap\bigcup_tB(t)=\varnothing$, and therefore $P^*\cap\Lambda(\Gamma)=\varnothing$, because $\Lambda(\Gamma)\subset R_0$.

Let $Q$ be a quaternionic projective $n$-plane complementary to $P^*$, and let
$$\pi:X\setminus P^*\longrightarrow Q$$
be the projection with centre $P^*$. For every $n$-plane $P$ disjoint from $P^*$, the restriction $\pi|_P$ is induced by a linear isomorphism $\widetilde P\to\widetilde Q$, and hence is a diffeomorphism $P\to Q$. In particular, $\pi|_{P_s}:P_s\to Q$ is a diffeomorphism for every $s$.

Define
$$F:\Lambda(\Gamma) \longrightarrow Q\times\partial F_r,\qquad F(x)=(\pi(x),\sigma(x)),$$
where $\sigma(x)$ is the unique word with $x\in P_{\sigma(x)}$. Then $F$ is bijective. The map $\sigma$ is continuous: if $x\in P_s$, then $x\in\operatorname{Int}B_k(s)$, and by Theorem~\ref{thm:residual-limit-set} and Lemma~\ref{lem:finite-level}(ii), every point of $\Lambda(\Gamma)\cap\operatorname{Int}B_k(s)$ lies on a plane $P_{s'}$ with $s'$ sharing the first $k$ letters of $s$. Hence $F$ is continuous. Since $\Lambda(\Gamma)$ is compact and $Q\times\partial F_r$ is Hausdorff, $F$ is a homeomorphism. Finally, $Q\cong\mathbb HP^n$.
\end{proof}

From now on we assume $\mu\geq\mu_0$.

\subsection{The tiling and the quotient manifold}

\begin{lemma}[Uniform avoidance of deep domains]
\label{lem:uniform-avoidance}
Let $K\subset\Omega(\Gamma)$ be compact. There exists $N\geq1$ such that $K\cap B(w)=\varnothing$ for every reduced word $w$ with $|w|\geq N$.
\end{lemma}

\begin{proof}
Since $K$ and $\Lambda(\Gamma)$ are disjoint compact sets, $\delta=\operatorname{dist}(K,\Lambda(\Gamma))>0$. Choose $N$ with $\eta(\lambda^{N-1}\operatorname{diam}(\operatorname{Gr}))<\delta$. If $|w|=k\geq N$, extend $w$ to an infinite reduced word $s$. By \eqref{eq:uniform-shrinking}, every point of $B(w)=B_k(s)$ lies within distance less than $\delta$ of $P_s\subset\Lambda(\Gamma)$. Hence $B(w)\cap K=\varnothing$.
\end{proof}

\begin{theorem}[Tiling, freeness and proper discontinuity]
\label{thm:tiling}
Let $\mu\geq\mu_0$.
\begin{enumerate}[label=\textup{(\alph*)}]
\item Distinct tiles have disjoint interiors, and $\gamma u(W)=v(W)$ if and only if $\gamma u=v$. In particular, tile stabilisers are trivial.
\item Every compact subset of $\Omega(\Gamma)$ meets only finitely many tiles. Thus the translates of $W$ form a locally finite fundamental tiling of $\Omega(\Gamma)$.
\item $\Gamma$ acts freely and properly discontinuously on $\Omega(\Gamma)$, with compact fundamental domain $W$.
\item $M_\Gamma=\Omega(\Gamma)/\Gamma$ is a closed, connected, orientable smooth manifold of real dimension $8n+4$. It is obtained from $W$ by identifying each $x\in\Sigma_j^-$ with $\gamma_j(x)\in\Sigma_j^+$, $1\leq j\leq r$, and there are no other identifications.
\end{enumerate}
\end{theorem}

\begin{proof}
(a) If $u\neq v$, then $u^{-1}v\neq1$, and Theorem~\ref{thm:freeness} gives $u(\operatorname{Int}W)\cap v(\operatorname{Int}W)=\varnothing$. If $\gamma u(W)=v(W)$ but $\gamma u\neq v$, then these two equal tiles, which have nonempty interior, would have disjoint interiors. This is impossible.

(b) Let $K\subset\Omega(\Gamma)$ be compact, and choose $N$ as in Lemma~\ref{lem:uniform-avoidance}. If $|v|\geq N$, then $v(W)\subset B(v)$ is disjoint from $K$. There are only finitely many reduced words of length less than $N$.

(c) \emph{Freeness.} Let $x\in\Omega(\Gamma)$ and suppose $\gamma x=x$. The set $E_x=\{v\in\Gamma:x\in v(W)\}$ is finite and nonempty by (b), and $\gamma E_x=E_x$. Hence left multiplication by $\gamma$ permutes the finite set $E_x$, so $\gamma^mv=v$ for some $m\geq1$ and some $v\in E_x$. Thus $\gamma^m=1$, and $\gamma=1$ because free groups are torsion-free.

\emph{Proper discontinuity.} This follows from (b) and Proposition~\ref{prop:proper}. Since $\Omega(\Gamma)=\Gamma W$, the set $W$ is a fundamental domain.

(d) A free, properly discontinuous action by diffeomorphisms has a smooth Hausdorff quotient of the same dimension, and $\dim_{\mathbb R}\mathbb HP^{2n+1}=8n+4$. The quotient is compact because $W$ surjects onto it. It is orientable because $\operatorname{GL}(2n+2,\mathbb H)$ is connected, so $\Gamma$ acts by orientation-preserving diffeomorphisms. It is connected because $\Omega(\Gamma)$ is connected (Theorem~\ref{thm:simply-connected}).

For the gluing, let $\gamma=t_1\cdots t_m$ be reduced. If $m\geq2$, then $\gamma(W)\subset t_1(B(t_2))\subset\operatorname{Int}B(t_1)$, so $\gamma(W)\cap W=\varnothing$. If $m=1$, then $\gamma(W)\cap W=\partial B(t_1)$, and $t_1$ maps $\partial B(t_1^{-1})$ onto $\partial B(t_1)$.
\end{proof}

\subsection{The Kulkarni limit set and equicontinuity}

We recall the definition of the Kulkarni limit set \cite{Kulkarni}; see also \cite[Chapter~3]{CNS}. A point $x\in X$ is a \emph{cluster point} of the family $\{\gamma(A)\}_{\gamma\in\Gamma}$ if there exist pairwise distinct $\gamma_m\in\Gamma$ and points $a_m\in A$ with $\gamma_m(a_m)\to x$. Let
\begin{itemize}
\item $L_0(\Gamma)$ be the closure of the set of points with infinite isotropy group;
\item $L_1(\Gamma)$ be the closure of the set of cluster points of $\{\gamma(x)\}$ for $x\in X\setminus L_0(\Gamma)$;
\item $L_2(\Gamma)$ be the closure of the set of cluster points of $\{\gamma(K)\}$ for compact sets $K\subset X\setminus(L_0(\Gamma)\cup L_1(\Gamma))$.
\end{itemize}
The \emph{Kulkarni limit set} is $\Lambda_{\mathrm{Kul}}(\Gamma)=L_0(\Gamma)\cup L_1(\Gamma)\cup L_2(\Gamma)$.

\begin{theorem}
\label{thm:kulkarni}
For $\mu\geq\mu_0$, we have $\Lambda_{\mathrm{Kul}}(\Gamma)=\Lambda(\Gamma)$.
\end{theorem}

\begin{proof}
\emph{Step 1: $L_0(\Gamma)=\Lambda(\Gamma)$.} For $h\in\Gamma$, every point of $h(L_j)\cup h(M_j)$ is fixed by $h\gamma_jh^{-1}$, which has infinite order, by Lemma~\ref{lem:canonical}(c). These points are dense in $\Lambda(\Gamma)$. Indeed, for $s\in\partial F_r$ the plane $s_1\cdots s_k(\operatorname{core}(s_{k+1}))$ lies in $B_{k+1}(s)$, which converges to $P_s$ by \eqref{eq:uniform-shrinking}. Conversely, points of $\Omega(\Gamma)$ have trivial isotropy by Theorem~\ref{thm:tiling}(c). Since $\Lambda(\Gamma)$ is closed, $L_0(\Gamma)=\Lambda(\Gamma)$.

\emph{Step 2: $L_1(\Gamma)\cup L_2(\Gamma)\subset\Lambda(\Gamma)$.} Let $K\subset\Omega(\Gamma)=X\setminus L_0(\Gamma)$ be compact; a point is a special case. By Theorem~\ref{thm:tiling}(b), $K\subset\bigcup_{|v|\leq N}v(W)$ for some $N$. If the $\gamma_m$ are pairwise distinct, then $|\gamma_m|\to\infty$. Moreover,
$$\gamma_m(a_m)\in(\gamma_mv)(W)\subset B(\gamma_mv)\quad\text{with}\quad|\gamma_mv|\geq|\gamma_m|-N\to\infty.$$
By \eqref{eq:uniform-shrinking}, $\operatorname{dist}(\gamma_m(a_m),\Lambda(\Gamma))\to0$. Hence every cluster point lies in $\Lambda(\Gamma)$, and since $\Lambda(\Gamma)$ is closed, $L_1(\Gamma)\cup L_2(\Gamma)\subset\Lambda(\Gamma)$.
\end{proof}

\begin{proposition}
\label{prop:eq}
The equicontinuity region $\operatorname{Eq}(\Gamma)$ is contained in $\Omega(\Gamma)$.
\end{proposition}

\begin{proof}
Let $x\in h(L_j)$ with $h\in\Gamma$, and put $f=h\gamma_jh^{-1}$. Since $g_\mu^{-k}[a:b]=[a:\mu^{2k}b]\to[0:b]$ whenever $b\neq0$, every neighbourhood of $x$ contains points $y$ with $f^{-k}(y)\to h(M_j)$. On the other hand, $f^{-k}(x)=x$ and $\operatorname{dist}(x,h(M_j))>0$. Hence $\{f^{-k}\}$ is not equicontinuous at $x$. Such points are dense in $\Lambda(\Gamma)$ by the proof of Theorem~\ref{thm:kulkarni}, and $\operatorname{Eq}(\Gamma)$ is open. Therefore $\operatorname{Eq}(\Gamma)\cap\Lambda(\Gamma)=\varnothing$.
\end{proof}

\begin{remark}
For $n=0$, where $\mathbb HP^1=S^4$ and $\Gamma$ is a classical Schottky group, equality $\operatorname{Eq}(\Gamma)=\Omega(\Gamma)$ holds. For $n\geq1$ we leave open whether $\operatorname{Eq}(\Gamma)=\Omega(\Gamma)$; see Question~\ref{q:eq}. A natural approach is to compare with the equicontinuity regions of the cyclic subgroups $\langle w\rangle$, $w\in\Gamma$, which are described in \cite{DuttaGongopadhyayMondal2026b}.
\end{remark}

\section{The fibration of the domain of discontinuity and simple connectivity}
\label{sec:5}

Fix the core plane $P=L_1$. It is a limiting plane: $L_1=P_s$ for $s=\gamma_1\gamma_1\gamma_1\cdots$, since $L_1$ is fixed by $\gamma_1$ and lies in every $B_k(s)=\gamma_1^{k-1}(B_1^+)$. In particular, $P\subset\Lambda(\Gamma)$. Choose a quaternionic projective $n$-plane $Q$ with $Q\cap P=\varnothing$. Projection from $P$ defines a smooth submersion
$$ \pi:X\setminus P\longrightarrow Q. $$
For $y\in Q$, let $\overline{K}_y$ be the quaternionic projective $(n+1)$-plane spanned by $P$ and $y$, with underlying vector space $\widetilde K_y=\widetilde P\oplus\widetilde y$, and put
$$ K_y=\overline{K}_y\setminus P\cong\mathbb H^{n+1}. $$
Then $K_y=\pi^{-1}(y)$.

\begin{lemma}[Intersections of mirrors with fibres]
\label{lem:fibre-mirror}
Let $\Phi$ be a quaternionic Hermitian form of signature $(n+1,n+1)$ on $\mathbb H^{2n+2}$ whose null set $\Sigma_\Phi$ is disjoint from $P$. Then for every $y\in Q$:
\begin{enumerate}[label=\textup{(\alph*)}]
\item the restriction of $\Phi$ to $\widetilde K_y$ is nondegenerate, of signature $(1,n+1)$ or $(n+1,1)$, and $\overline K_y$ is transverse to $\Sigma_\Phi$;
\item in the affine chart $K_y\cong\mathbb H^{n+1}$, the set $\{\Phi\geq0\}\cap K_y$ is a closed ellipsoidal ball if $\Phi<0$ on $\widetilde P\setminus\{0\}$, and the complement of an open ellipsoidal ball if $\Phi>0$ on $\widetilde P\setminus\{0\}$.
\end{enumerate}
In particular, this applies to every mirror $\partial B(w)$, $w\in\Gamma$, since it is the null set of the form $\Phi^\pm\circ(uA_j)^{-1}$ for suitable $u\in\Gamma$ and $j$, and it lies in $\Omega(\Gamma)$, hence is disjoint from $P$.
\end{lemma}

\begin{proof}
By Lemma~\ref{lem:hermitian}(b), $\Phi|_{\widetilde P}$ is definite. Suppose it is negative definite; the other case is symmetric. Since $\Phi|_{\widetilde P}$ is nondegenerate, $\widetilde K_y=\widetilde P\oplus u\mathbb H$ for a vector $u$ that is $\Phi$-orthogonal to $\widetilde P$. Then
$$\Phi(x+ut)=\Phi(x)+|t|^2\Phi(u),\qquad x\in\widetilde P,\ t\in\mathbb H.$$
A maximal positive subspace for $\Phi$ has dimension $n+1$. Since $(n+1)+(n+2)>2n+2$, it meets $\widetilde K_y$ in some $z=x+ut\neq0$ with $\Phi(z)>0$. As $\Phi(x)\leq0$, this forces $\Phi(u)>0$. Hence $\Phi|_{\widetilde K_y}$ is nondegenerate of signature $(1,n+1)$, and transversality follows from Lemma~\ref{lem:hermitian}(c).

In the affine chart $x\mapsto[x+u]$, $x\in\widetilde P$, we have
$$\{\Phi\geq0\}=\{-\Phi(x)\leq\Phi(u)\}.$$
Since $-\Phi|_{\widetilde P}$ is a positive definite Hermitian form, this set is a closed ellipsoidal ball.
\end{proof}

\begin{lemma}[Intersections of limiting planes with fibres]
\label{lem:fibre-leaves}
Every limiting plane $P_s\neq P$ meets each fibre $K_y$ in exactly one point.
\end{lemma}

\begin{proof}
Let $\widetilde{P}$, $\widetilde{P}_s$ and $\widetilde{K}_y$ be the corresponding quaternionic vector subspaces of $\mathbb{H}^{2n+2}$, of quaternionic dimensions $n+1$, $n+1$ and $n+2$. The dimension formula gives
$$\dim_{\mathbb H}(\widetilde{K}_y\cap\widetilde{P}_s)\geq(n+2)+(n+1)-(2n+2)=1.$$
Suppose the dimension were at least two. Since $\widetilde{P}$ is a hyperplane in $\widetilde{K}_y$, we would have $(\widetilde{K}_y\cap\widetilde{P}_s)\cap\widetilde{P}\neq\{0\}$. This gives a point of $P_s\cap P$, contradicting Lemma~\ref{lem:disjointness-continuity}. Hence the intersection is one-dimensional, which is exactly one point of $P_s$. This point is not in $P$, so it lies in $K_y$.
\end{proof}

We use the standard notion of a smooth locally trivial fibre bundle; see \cite{Husemoller}. Since $\Omega(\Gamma)$ is not compact and $\pi|_{\Omega(\Gamma)}$ is not proper, Ehresmann's fibration theorem does not apply directly. We therefore use the following version for exhaustions.

\begin{lemma}[Ehresmann lemma for exhaustions]
\label{lem:ehresmann}
Let $p:E\to B$ be a smooth submersion onto a connected manifold $B$. Suppose that
$$E=\bigcup_{k\geq0}E_k,$$
where the $E_k$ are compact codimension-zero submanifolds with boundary, $E_k\subset\operatorname{Int}E_{k+1}$, and each restriction $p|_{\partial E_k}$ is a submersion. Then $p$ is a surjective, smooth, locally trivial fibre bundle.
\end{lemma}

\begin{proof}
The boundaries $\partial E_k$ are pairwise disjoint, and every compact subset of $E$ meets only finitely many of them.

\emph{Lifting.} Let $y_0\in B$, and let $\psi:U\to\mathbb R^d$ be a chart with $\psi(y_0)=0$ and $\psi(U)\supset\overline{B_2(0)}$. We construct vector fields $\xi_1,\ldots,\xi_d$ on $p^{-1}(U)$ with $dp(\xi_i)=\partial_i$ that are tangent to every $\partial E_k$.
\begin{itemize}
\item Near a point not on $\bigcup_k\partial E_k$, any local lift will do; local lifts exist by the local normal form of submersions.
\item Near a point $x\in\partial E_k$, choose coordinates $(z_1,\ldots,z_N)$ on a neighbourhood $V$ of $x$ in which $\partial E_k\cap V=\{z_1=0\}$; the other boundaries $\partial E_l$, $l\neq k$, do not meet $V$ if $V$ is small. Since $p|_{\partial E_k}$ is a submersion, there is a vector field $\eta$ on $\partial E_k\cap V$, tangent to $\partial E_k$, with $dp(\eta)=\partial_i$. Extend $\eta$ to $V$ so that it is independent of $z_1$, and correct it by a vertical vector field so that it lifts $\partial_i$ on all of $V$. This is possible because $\ker dp$ is a smooth subbundle and the difference between two lifts is vertical. The resulting lift is still tangent to $\partial E_k$ along $\{z_1=0\}$.
\item Glue these local lifts with a partition of unity. Lifts form an affine space, and tangency to $\partial E_k$ is preserved under affine combinations, so the result is a lift tangent to every $\partial E_k$.
\end{itemize}

\emph{Flows.} For $c\in\overline{B_1(0)}$, the vector field $X_c=\sum_ic_i\xi_i$ is $p$-related to the constant vector field $c$. Let $x\in E_k\cap p^{-1}(y_0)$. The integral curve of $X_c$ starting at $x$ remains in the compact set $E_k\cap p^{-1}(\psi^{-1}(\overline{B_1(0)}))$, because $X_c$ is tangent to $\partial E_k$. Hence it exists for $0\leq t\leq1$.

\emph{Trivialisation.} The map $\Psi(c,x)=\mathrm{Fl}^{X_c}_1(x)$ is smooth, maps $B_1(0)\times p^{-1}(y_0)$ into $p^{-1}(\psi^{-1}(B_1(0)))$, and satisfies $p\circ\Psi(c,x)=\psi^{-1}(c)$. Its inverse is
$$x'\longmapsto\Bigl(\psi p(x'),\ \mathrm{Fl}^{X_{-\psi p(x')}}_1(x')\Bigr).$$
So $\Psi$ is a local trivialisation.

\emph{Surjectivity.} The same argument applied around any $y\in\overline{p(E)}$ shows that $p(E)$ is closed. It is open because $p$ is a submersion. Since $B$ is connected, $p(E)=B$.
\end{proof}

\begin{theorem}[Fibration of $\Omega(\Gamma)$]
\label{thm:fibration}
For $\mu\geq\mu_0$, the restriction
$$p=\pi|_{\Omega(\Gamma)}:\Omega(\Gamma)\longrightarrow Q\cong\mathbb HP^n$$
is a smooth locally trivial fibre bundle. Its fibre over $y\in Q$ is
$$K_y\cap\Omega(\Gamma)=K_y\setminus\bigl(\Lambda(\Gamma)\cap K_y\bigr)\cong S^{4n+4}\setminus C_y,$$
where $C_y=(\Lambda(\Gamma)\cap K_y)\cup\{\infty\}$ is homeomorphic to $\partial F_r$; in particular, $C_y$ is a Cantor set for $r\geq2$. The fibration is not $\Gamma$-equivariant.
\end{theorem}

\begin{proof}
Apply Lemma~\ref{lem:ehresmann} with $E=\Omega(\Gamma)$ and $E_k=F_k$; by Lemma~\ref{lem:finite-level}(iv) and Theorem~\ref{thm:tiling}, these sets form an exhaustion of the required type. Every component of $\partial F_k$ is a mirror $\partial B(w)$. By Lemma~\ref{lem:fibre-mirror}, each fibre closure $\overline K_y$ is transverse to it, so $p$ restricted to it is a submersion.

The fibre over $y$ is $K_y\cap\Omega(\Gamma)$. By Lemma~\ref{lem:fibre-leaves}, the map $s\mapsto P_s\cap K_y$ is a continuous injection
$$\partial F_r\setminus\{s_P\}\to K_y,$$
where $s_P=\gamma_1\gamma_1\cdots$; continuity follows from Lemma~\ref{lem:disjointness-continuity}. Extend it to $\partial F_r$ by sending $s_P$ to the point at infinity of the one-point compactification $K_y\cup\{\infty\}\cong S^{4n+4}$. The extension is continuous at $s_P$, because $P_s\to P$ as $s\to s_P$. It is a continuous bijection onto $C_y$ from a compact space to a Hausdorff space, hence a homeomorphism.

The fibration is not $\Gamma$-equivariant because $\gamma_2$ does not preserve $P=L_1$.
\end{proof}

\subsection{Simple connectivity of the domain}

\begin{theorem}[Simple connectivity]
\label{thm:simply-connected}
For $\mu\geq\mu_0$, the domain $\Omega(\Gamma)$ is connected and simply connected. Consequently, the quotient map $\Omega(\Gamma)\to M_\Gamma$ is the universal covering, and
$$ \pi_1(M_\Gamma)\cong\Gamma\cong F_r. $$
\end{theorem}

\begin{proof}
Put $U_k=X\setminus R_k$. By Lemma~\ref{lem:finite-level}(ii), the sets $U_k$ are open and increasing, and by Theorem~\ref{thm:residual-limit-set},
$$\bigcup_kU_k=X\setminus\bigcap_kR_k=\Omega(\Gamma).$$
Each $R_k$ is a finite disjoint union of closed sets $D_i=h_i(B^\pm)$ with $h_i\in\operatorname{PGL}(2n+2,\mathbb H)$. By Lemma~\ref{lem:canonical}(b), each $D_i$ is a closed tubular neighbourhood of a quaternionic projective $n$-plane $C_i$, and $D_i\setminus C_i\cong\partial D_i\times(0,1]$. Pushing points of $D_i\setminus C_i$ outwards along the $(0,1]$-coordinate gives a deformation retraction of $X\setminus\coprod_iC_i$ onto $X\setminus\coprod_i\operatorname{Int}D_i$. The latter is a compact manifold with boundary whose interior is $U_k$, so it is homotopy equivalent to $U_k$, using a collar of the boundary. Hence
$$U_k\simeq X\setminus\coprod_iC_i.$$

Let $N=\coprod_iC_i$, a closed submanifold of $X$ of real dimension $4n$ and codimension $4n+4\geq4$. Let $f:S^1\to X\setminus N$ be a loop. Since $X$ is simply connected, $f$ extends to a smooth map $F:D^2\to X$. By the transversality theorem (see \cite[Chapter~3]{Hirsch}), $F$ can be perturbed relative to $\partial D^2$ to be transverse to $N$. Since $\dim D^2+\dim N=4n+2<8n+4=\dim X$, transversality means $F(D^2)\cap N=\varnothing$. Thus $f$ is null-homotopic in $X\setminus N$, and $X\setminus N$ is simply connected. The same argument applied to paths shows that $X\setminus N$ is connected. Thus each $U_k$ is connected and simply connected.

Every loop in $\Omega(\Gamma)$, and every null-homotopy of it, has compact image, and therefore lies in some $U_k$. Hence $\Omega(\Gamma)$ is simply connected; connectedness follows in the same way. Since the action of $\Gamma$ is free and properly discontinuous (Theorem~\ref{thm:tiling}), the quotient map is a covering with deck group $\Gamma$. As $\Omega(\Gamma)$ is simply connected, this covering is universal and $\pi_1(M_\Gamma)\cong\Gamma\cong F_r$.
\end{proof}

\section{Topology of the quotient}
\label{sec:6}

\subsection{Standard boundary pairing model}

This subsection treats an abstract construction: removing balls from a sphere and identifying the resulting boundary components in pairs. Let $m\geq2$, let $D^m\subset\mathbb R^m$ be the closed unit ball, and let
$$\rho:S^{m-1}\to S^{m-1},\qquad \rho(x_1,x_2,\ldots,x_m)=(-x_1,x_2,\ldots,x_m).$$

\begin{definition}
\label{def:pairing}
\emph{Standard pairing data of rank $r$} on $S^m$ consist of orientation-preserving smooth embeddings $e_j^\pm:D^m\to S^m$, for $1\leq j\leq r$, with pairwise disjoint images $B_j^\pm=e_j^\pm(D^m)$, together with diffeomorphisms $\varphi_j:\partial B_j^-\to\partial B_j^+$ such that each map
$$\psi_j=(e_j^+)^{-1}\circ\varphi_j\circ e_j^-|_{S^{m-1}}:S^{m-1}\longrightarrow S^{m-1}$$
is isotopic to $\rho$. The \emph{model manifold} $W_r$ is obtained from $S^m\setminus\bigcup_j\operatorname{Int}(B_j^-\cup B_j^+)$ by identifying $x\in\partial B_j^-$ with $\varphi_j(x)$. It carries the smooth structure obtained from collars of the boundary components.
\end{definition}

The maps $e_j^\pm$ preserve orientation and $\rho$ reverses it. Hence each $\varphi_j$ reverses the boundary orientations induced from the balls, and therefore also those induced from the complement. Consequently, $W_r$ is a closed, connected, oriented smooth $m$-manifold.

\begin{lemma}[Topology of the standard pairing model]
\label{lem:model}
For standard pairing data of rank $r\geq0$ on $S^m$,
$$ W_r\cong \mathop{\#}_{j=1}^{r}(S^{m-1}\times S^1), $$
where the empty connected sum ($r=0$) is understood to be $S^m$.
\end{lemma}

\begin{proof}
We use the disc theorem of Palais \cite{Palais}; see also \cite[Chapter~8]{Hirsch} and \cite{Kosinski}. It states that any two orientation-preserving embeddings of $\coprod_{i=1}^kD^m$ into the interior of a connected oriented $m$-manifold are ambient isotopic. We also use that the mapping tori of isotopic diffeomorphisms are diffeomorphic.

\emph{Step 1: invariance.} Let $H$ be a diffeomorphism of $S^m$ isotopic to the identity. Replacing $e_j^\pm$ by $H\circ e_j^\pm$ and $\varphi_j$ by $H\circ\varphi_j\circ H^{-1}$ leaves every $\psi_j$ unchanged, and $H$ induces a diffeomorphism of the model manifolds. Moreover, changing $\varphi_j$ by an isotopy does not change the diffeomorphism type of $W_r$, since the isotopy can be absorbed in a collar.

\emph{Step 2: $r\leq1$.} For $r=0$ there is nothing to prove. Let $r=1$. Write $S^m\subset\mathbb R^m\times\mathbb R$, fix $0<\varepsilon<1$, and define
$$c^+(x)=\bigl(\varepsilon x,\sqrt{1-\varepsilon^2|x|^2}\bigr),\qquad c^-(x)=\bigl(\varepsilon\rho(x),-\sqrt{1-\varepsilon^2|x|^2}\bigr).$$
These are orientation-preserving embeddings onto the polar caps; the factor $\rho$ compensates for the orientation-reversing map $t\mapsto-t$. By the disc theorem and Step~1, we may assume $e_1^\pm=c^\pm$.

The complement of the open caps is identified with $S^{m-1}\times[0,1]$ by
$$(y,\tau)\mapsto\bigl(\sqrt{1-t(\tau)^2}\,y,\ t(\tau)\bigr),$$
where $t$ increases from $-\sqrt{1-\varepsilon^2}$ to $\sqrt{1-\varepsilon^2}$. In these coordinates, $c^+(x)=(x,1)$ and $c^-(x)=(\rho(x),0)$ on the boundary spheres. Hence $W_1$ is the mapping torus of $f=\psi_1\circ\rho^{-1}$. Since $f$ is isotopic to the identity, $W_1\cong S^{m-1}\times S^1$.

\emph{Step 3: induction.} Let $r\geq2$. Since $m\geq2$, the complement of the balls $B_j^\pm$ with $j<r$ is connected. Choose a smooth arc from $\partial B_r^-$ to $\partial B_r^+$ whose interior misses all the balls, and let $D$ be a small regular neighbourhood of $B_r^-\cup(\text{arc})\cup B_r^+$. After smoothing corners, $D$ is a boundary connected sum of two balls, hence a smoothly embedded closed $m$-ball. By the disc theorem, $D'=S^m\setminus\operatorname{Int}D$ is also a smoothly embedded closed ball, and it contains $B_j^\pm$ for all $j<r$.

Write $W_r=P\cup_{\partial D}Q$, where $P$ is obtained from $D'$ by the first $r-1$ identifications and $Q$ from $D$ by the last one. Capping $P$ with a ball gives a sphere carrying the data $(e_j^\pm,\varphi_j)_{j<r}$, which are still standard because the $\psi_j$ are unchanged; so $P\cup(\text{ball})\cong W_{r-1}$. Likewise $Q\cup(\text{ball})\cong W_1\cong S^{m-1}\times S^1$ by Step~2. By the disc theorem, the capping balls are standard, hence
$$W_r\cong W_{r-1}\#(S^{m-1}\times S^1).$$
The orientation of the summand plays no role, because $S^{m-1}\times S^1$ admits an orientation-reversing diffeomorphism. The lemma follows by induction on $r$.
\end{proof}

\begin{remark}
The isotopy condition on $\psi_j$ cannot be dropped. If some $\psi_j$ preserves orientation, the result is not orientable; for $r=1$ it is the twisted product $S^{m-1}\widetilde\times S^1$. Moreover, for $m\geq5$, the group $\pi_0\operatorname{Diff}^+(S^{m-1})$ may be nontrivial, so an orientation-reversing $\psi_j$ that is not isotopic to $\rho$ may produce a manifold homeomorphic, but not diffeomorphic, to $\mathop{\#}_{j=1}^{r}(S^{m-1}\times S^1)$.
\end{remark}

\subsection{The rank-one case}

\begin{proposition}[The rank-one quotient]
\label{prop:rank-one}
Let $r=1$, and after conjugation let $\gamma_1=g_\mu$. Then:
\begin{enumerate}[label=\textup{(\alph*)}]
\item $\Lambda(\Gamma)=L_0\cup M_0$ and $\Omega(\Gamma)=X\setminus(L_0\cup M_0)$;
\item $\Omega(\Gamma)\cong\Sigma\times\mathbb R$, where $\Sigma=\{[a:b]:|a|=|b|\}$, and $g_\mu$ acts by translation by $2\log\mu$ on the $\mathbb R$ factor;
\item $M_\Gamma\cong\Sigma\times S^1$, where the map $\Sigma\to\mathbb HP^n$, $[a:b]\mapsto[a]$, is an $S^{4n+3}$-bundle;
\item $M_\Gamma$ is a smooth fibre bundle over $L_0\cong\mathbb HP^n$, via $[a:b]\mapsto[a:0]$, with fibre $S^{4n+3}\times S^1$. Each fibre is the rank-one model manifold of Lemma~\ref{lem:model} with $m=4n+4$.
\end{enumerate}
\end{proposition}

\begin{proof}
(a) For $r=1$, $\partial F_1$ consists of the two words $\gamma_1\gamma_1\cdots$ and $\gamma_1^{-1}\gamma_1^{-1}\cdots$, whose limiting planes are $L_0$ and $M_0$. Now apply Theorem~\ref{thm:residual-limit-set}.

(b) The map
$$[a:b]\longmapsto\Bigl(\bigl[a:b\,|a|/|b|\bigr],\ \log(|a|/|b|)\Bigr)$$
is well defined, because $|aq|/|bq|=|a|/|b|$ for $q\in\mathbb H^*$. It is a diffeomorphism $\Omega(\Gamma)\to\Sigma\times\mathbb R$ with inverse $([a:b],t)\mapsto[e^ta:b]$. Since $g_\mu$ multiplies $|a|/|b|$ by $\mu^2$ and leaves the first component unchanged, it acts as $(\sigma,t)\mapsto(\sigma,t+2\log\mu)$.

(c) This follows from (b). The fibre of $\Sigma\to\mathbb HP^n$ over $[a_0]$ is $\{[a_0:b]:|b|=|a_0|\}\cong S^{4n+3}$.

(d) The projection $[a:b]\mapsto[a:0]$ is $g_\mu$-invariant and corresponds, under (b), to the bundle $\Sigma\times S^1\to\mathbb HP^n$, whose fibre is $S^{4n+3}\times S^1$.
\end{proof}

\subsection{Rational cohomology of the quotient}

\begin{theorem}[Betti numbers]
\label{thm:betti}
For $\mu\geq\mu_0$, $r\geq1$ and $0\leq i\leq n$,
$$b_{4i}(M_\Gamma)=1,\quad b_{4i+1}(M_\Gamma)=r,\quad b_{4n+3+4i}(M_\Gamma)=r,\quad b_{4n+4+4i}(M_\Gamma)=1,$$
and all other rational Betti numbers of $M_\Gamma$ vanish. In particular,
$$\chi(M_\Gamma)=2(n+1)(1-r).$$
\end{theorem}

\begin{proof}
We use rational coefficients throughout and put $c=4n+4$. Let $u\in H^4(X)$ be a generator, so that $H^*(X)=\mathbb Q[u]/(u^{2n+2})$. Every element of $\Gamma$ acts trivially on $H^*(X)$, because $\operatorname{PGL}(2n+2,\mathbb H)$ is connected.

\emph{Step 1: cohomology of $W$.} By Lemma~\ref{lem:canonical}(b), $W\simeq X\setminus Y$, where $Y=\coprod_kC_k$ is the union of the $2r$ core planes. Their normal bundles are quaternionic, hence oriented. By excision and the Thom isomorphism,
$$H^q(X,X\setminus Y)\cong\bigoplus_kH^{q-c}(C_k).$$
The map $H^{c+4i}(X,X\setminus Y)\to H^{c+4i}(X)$ sends $\tau_k\cdot u^i$ to $u^{n+1+i}\neq0$, since every $C_k$ is homologous to a standard $\mathbb HP^n$, whose Poincar\'e dual is $u^{n+1}$. Hence this map is surjective, with kernel $\{(a_k):\sum_ka_k=0\}$ of dimension $2r-1$. The long exact sequence of the pair $(X,X\setminus Y)$ then gives:
\begin{itemize}
\item $H^{4i}(W)=\mathbb Q\,u^i$ for $0\leq i\leq n$;
\item $H^{4n+3+4i}(W)\cong\{a\in\mathbb Q^{2r}:\sum_ka_k=0\}$;
\item $H^q(W)=0$ for all other $q$.
\end{itemize}
By naturality of the coboundary, the restriction of the class with coefficients $(a_k)$ to the $k$-th boundary component $\Sigma_k$ is $a_k\,\sigma_k\cup u^i$. Here $\sigma_k\in H^{4n+3}(\Sigma_k)$ is the class dual to the fibre sphere, oriented as the boundary of a normal disc.

\emph{Step 2: cohomology of a mirror.} $\Sigma_k$ is the sphere bundle of the normal bundle of $C_k$. Its Euler class lies in $H^{c}(\mathbb HP^n)=0$. By the Gysin sequence,
$$H^*(\Sigma_k)=H^*(\mathbb HP^n)\oplus H^*(\mathbb HP^n)\cdot\sigma_k.$$
Thus $b_{4i}(\Sigma_k)=b_{4n+3+4i}(\Sigma_k)=1$ for $0\leq i\leq n$, and all other Betti numbers of $\Sigma_k$ vanish.

\emph{Step 3: the Mayer--Vietoris sequence.} By Theorem~\ref{thm:tiling}(d), $M_\Gamma$ is obtained from $W$ by gluing along $\gamma_j:\Sigma_j^-\to\Sigma_j^+$. Let $N_j\subset M_\Gamma$ be the image of $\Sigma_j^-$, a two-sided hypersurface identified with $\Sigma_j^-$. Let $T_j\cong\Sigma_j^-\times(-1,1)$ be disjoint tubular neighbourhoods of the $N_j$. Put $\mathcal A=M_\Gamma\setminus\bigcup_jN_j$, which is the image of $\operatorname{Int}W$ and is homotopy equivalent to $W$, and $\mathcal B=\bigcup_jT_j\simeq\coprod_j\Sigma_j^-$. Then
$$\mathcal A\cap\mathcal B\simeq\coprod_j\bigl(\Sigma_j^-\sqcup\Sigma_j^+\bigr),$$
where the two sides of $N_j$ are identified with $\Sigma_j^-$ and, via $\gamma_j$, with $\Sigma_j^+$. The Mayer--Vietoris sequence of $(\mathcal A,\mathcal B)$ reads
$$\begin{aligned}\cdots\to H^q(M_\Gamma)&\to H^q(W)\oplus\bigoplus_jH^q(\Sigma_j^-)\\&\xrightarrow{\ \Theta\ }\bigoplus_j\bigl(H^q(\Sigma_j^-)\oplus H^q(\Sigma_j^+)\bigr)\to H^{q+1}(M_\Gamma)\to\cdots,\end{aligned}$$
$$\Theta(\alpha,\beta)=\Bigl(\alpha|_{\Sigma_j^-}-\beta_j,\ \alpha|_{\Sigma_j^+}-(\gamma_j^{-1})^*\beta_j\Bigr)_j.$$
Consider the surjection
$$\Psi:\bigoplus_j\bigl(H^q(\Sigma_j^-)\oplus H^q(\Sigma_j^+)\bigr)\to\bigoplus_jH^q(\Sigma_j^-),\qquad (x_j,y_j)\mapsto x_j-\gamma_j^*y_j.$$
Its kernel is exactly $\Theta(0\oplus\bigoplus_jH^q(\Sigma_j^-))$, since $\Psi(-\beta_j,-(\gamma_j^{-1})^*\beta_j)=0$ and the dimensions agree. Moreover, $\Theta$ is injective on $0\oplus\bigoplus_jH^q(\Sigma_j^-)$. Dividing out this summand therefore yields the exact sequence
$$\cdots\to H^q(M_\Gamma)\to H^q(W)\xrightarrow{\ \delta_q\ }\bigoplus_{j=1}^rH^q(\Sigma_j^-)\to H^{q+1}(M_\Gamma)\to\cdots,$$
where
$$\delta_q(\alpha)_j=\alpha|_{\Sigma_j^-}-\gamma_j^*\bigl(\alpha|_{\Sigma_j^+}\bigr).$$

\emph{Step 4: the maps $\delta_q$.}
\begin{itemize}
\item In degree $4i$: $\delta(u^i)=0$, since $\gamma_j^*u=u$.
\item In degree $4n+3+4i$: write $\gamma_j^*\sigma_j^+=\varepsilon\,\sigma_j^-$ with $\varepsilon=\pm1$. Then
$$\delta(a)_j=(a_{j^-}-\varepsilon\,a_{j^+})\,\sigma_j^-\cup u^i.$$
Since $\gamma_j=A_jg_\mu A_j^{-1}$, and $A_j$ preserves the orientations of $X$ and of the core planes (because $\operatorname{GL}(2n+2,\mathbb H)$ is connected), the sign $\varepsilon$ is the same for all $j$ and all configurations. It therefore equals its value for the canonical pair $(g_\mu,\Sigma^\pm)$.
\end{itemize}

\emph{Step 5: determination of $\varepsilon$.} Apply Steps 1--4 to the case $r=1$ in canonical position. Since $H^{4n+2}(\Sigma)=0$, we have $b_{4n+3}(M_\Gamma)=\dim\ker\delta_{4n+3}$. The domain of $\delta_{4n+3}$ is $\{a_-+a_+=0\}$, which is one-dimensional, and $\delta(a)=a_-(1+\varepsilon)$. On the other hand, $M_\Gamma\cong\Sigma\times S^1$ by Proposition~\ref{prop:rank-one}, so
$$b_{4n+3}(M_\Gamma)=b_{4n+3}(\Sigma)+b_{4n+2}(\Sigma)=1.$$
Hence $\delta_{4n+3}=0$, and therefore $\varepsilon=-1$.

\emph{Step 6: the general case.} In degree $4n+3+4i$, the map is $\delta(a)_j=a_{j^-}+a_{j^+}$ on $\{\sum_ka_k=0\}$. Its image is $\{d\in\mathbb Q^r:\sum_jd_j=0\}$: given such $d$, take $a_{j^-}=d_j$ and $a_{j^+}=0$. So $\delta$ has rank $r-1$ and kernel of dimension $r$. From the exact sequence,
$$H^q(M_\Gamma)\cong\operatorname{coker}\delta_{q-1}\oplus\ker\delta_q.$$
This gives:
\begin{itemize}
\item $b_{4i}=0+1=1$;
\item $b_{4i+1}=r+0=r$, since $\delta_{4i}=0$ with target $\mathbb Q^r$;
\item $b_{4n+3+4i}=0+r=r$;
\item $b_{4n+4+4i}=(r-(r-1))+0=1$;
\item all other $b_q$ vanish.
\end{itemize}
Finally,
$$\chi(M_\Gamma)=\sum_{i=0}^n(1-r-r+1)=2(n+1)(1-r).$$
As a check, $\chi(M_\Gamma)=\chi(W)=\chi(X)-2r\,\chi(\mathbb HP^n)$, since the mirrors are odd-dimensional and so have Euler characteristic zero.
\end{proof}

\begin{remark}
\leavevmode
\begin{enumerate}
\item For $n=0$, Theorem~\ref{thm:betti} gives the Betti numbers of $\#^{\,r}(S^3\times S^1)$, as expected for classical Schottky groups acting on $S^4=\mathbb HP^1$.
\item The Betti numbers of $M_\Gamma$ coincide with those of $\mathbb HP^n\times\mathop{\#}_{j=1}^{r}(S^{4n+3}\times S^1)$, and they satisfy Poincar\'e duality in dimension $8n+4$.
\end{enumerate}
\end{remark}

\subsection{Questions}

\begin{question}
\label{q:fibration}
Let $n\geq1$ and $r\geq2$. Does $M_\Gamma$ admit a smooth fibre bundle structure over $\mathbb HP^n$, for instance with fibre $\mathop{\#}_{j=1}^{r}(S^{4n+3}\times S^1)$?
\end{question}

The projection fibration of Theorem~\ref{thm:fibration} does not descend to $M_\Gamma$, and the Betti numbers give no obstruction. However, suppose $q:M_\Gamma\to\mathbb HP^n$ is a fibre bundle whose fibre $F$ satisfies $H^4(F;\mathbb Q)=0$. Then the Serre spectral sequence shows that $H^4(M_\Gamma;\mathbb Q)\cong\mathbb Q$ is pulled back from the base, so every class in it has vanishing $(n+1)$-st power. Computing the cup product $u^{n+1}\in H^{4n+4}(M_\Gamma;\mathbb Q)\cong\mathbb Q$ would therefore decide the question for such fibres.

\begin{question}
\label{q:eq}
Let $n\geq1$. Is $\operatorname{Eq}(\Gamma)=\Omega(\Gamma)$?
\end{question}

\section{An explicit example}
\label{sec:example}

Let $n=1$, so that $X=\mathbb HP^3$ and the core planes are quaternionic projective lines. Let $\mathbf i,\mathbf j\in\mathbb H$ be the standard units, and put
$$D=\begin{bmatrix}\mathbf i&0\\0&\mathbf j\end{bmatrix},\qquad D^{-1}=\begin{bmatrix}-\mathbf i&0\\0&-\mathbf j\end{bmatrix}.$$
Then $|Dx|=|x|$ for all $x\in\mathbb H^2$. Take
$$L_1=\{b=0\},\quad M_1=\{a=0\},\quad L_2=\{b=2Da\},\quad M_2=\{b=-2Da\},$$
with $A_1=I_4$ and
$$A_2=\begin{bmatrix}I_2&I_2\\2D&-2D\end{bmatrix},\qquad A_2^{-1}=\begin{bmatrix}\tfrac12I_2&\tfrac14D^{-1}\\[2pt]\tfrac12I_2&-\tfrac14D^{-1}\end{bmatrix}.$$
These four lines are pairwise disjoint, because the maps $\pm2D$ and $2D-(-2D)=4D$ are invertible. The generators are $\gamma_1=g_\mu$ and
$$\gamma_2=A_2g_\mu A_2^{-1}=\begin{bmatrix}\frac{\mu+\mu^{-1}}{2}I_2&\frac{\mu-\mu^{-1}}{4}D^{-1}\\[4pt](\mu-\mu^{-1})D&\frac{\mu+\mu^{-1}}{2}I_2\end{bmatrix}.$$
Note that the entries of $\gamma_2$ involve the non-commuting units $\mathbf i$ and $\mathbf j$.

\begin{proposition}
\label{prop:example}
For every $\mu\geq4$, the four mirror domains $B_1^\pm$ and $B_2^\pm$ are pairwise disjoint. Hence $\Gamma=\langle\gamma_1,\gamma_2\rangle$ is free of rank two. For $\mu$ sufficiently large, Theorem~\ref{thm:main} applies, and:
\begin{enumerate}[label=\textup{(\alph*)}]
\item $\Lambda(\Gamma)\cong S^4\times\mathcal C$, where $\mathcal C$ is a Cantor set;
\item $\Omega(\Gamma)$ is simply connected and fibres over $S^4\cong\mathbb HP^1$ with fibre $S^8$ minus a Cantor set;
\item $M_\Gamma$ is a closed orientable $12$-manifold with $\pi_1(M_\Gamma)\cong F_2$, nonzero rational Betti numbers
$$b_0=b_4=b_8=b_{12}=1,\qquad b_1=b_5=b_7=b_{11}=2,$$
and $\chi(M_\Gamma)=-4$.
\end{enumerate}
\end{proposition}

\begin{proof}
For $[a:b]\in X$, put $c=\tfrac12D^{-1}b$, so that $|c|=|b|/2$. Then $A_2^{-1}(a,b)=\tfrac12(a+c,a-c)$. Hence
$$B_2^+=\{|a+c|\geq\mu|a-c|\},\qquad B_2^-=\{|a-c|\geq\mu|a+c|\}.$$
Let $\tau$ denote the ratio of the smaller of $|a|,|c|$ to the larger. By the triangle inequality, the ratio $|a+c|/|a-c|$ lies in $\bigl[\frac{1-\tau}{1+\tau},\frac{1+\tau}{1-\tau}\bigr]$. A point of $B_2^\pm$ therefore requires $\frac{1+\tau}{1-\tau}\geq\mu$, that is, $\tau\geq\frac{\mu-1}{\mu+1}$.
\begin{itemize}
\item On $B_1^+=\{|a|\geq\mu|b|\}$ we have $\tau=|c|/|a|\leq\frac1{2\mu}$.
\item On $B_1^-=\{|b|\geq\mu|a|\}$ we have $\tau=|a|/|c|\leq\frac2\mu$.
\end{itemize}
For $\mu\geq4$, both bounds are smaller than $\frac{\mu-1}{\mu+1}$. Hence $B_1^\pm$ is disjoint from $B_2^\pm$. Moreover $B_1^+\cap B_1^-=\varnothing$ and $B_2^+\cap B_2^-=\varnothing$ by Lemma~\ref{lem:canonical}(a). Freeness then follows from the ping-pong argument of Theorem~\ref{thm:freeness}, which uses only the disjointness of the domains.

The remaining assertions are Theorem~\ref{thm:main} with $n=1$ and $r=2$, using $\mathbb HP^1\cong S^4$. In particular, $\chi(M_\Gamma)=2\cdot2\cdot(1-2)=-4$.
\end{proof}

\section{Conclusion}
We have constructed quaternionic Schottky groups in $\operatorname{PGL}(2n+2,\mathbb H)$ from conjugates of a diagonal quaternionic loxodromic transformation, and determined their limit sets and domains of discontinuity. The limit set is a Cantor family of quaternionic projective $n$-planes, homeomorphic to $\mathbb HP^n\times\partial F_r$, and coincides with the Kulkarni limit set. The group acts freely, properly discontinuously and cocompactly on its complement. This complement is simply connected and fibres over $\mathbb HP^n$ with fibre the complement of a Cantor set in $S^{4n+4}$. The quotient manifold has fundamental group $F_r$, and we computed its rational Betti numbers. In rank one the quotient is a fibre bundle over $\mathbb HP^n$ with fibre $S^{4n+3}\times S^1$. For higher rank, the existence of such a bundle structure remains open.

\section*{Declarations}
\noindent\textbf{AI declaration.}
We use Claude (Anthropic) to tighten some arguments. All mathematical statements and proofs were independently
reviewed and verified by the authors, who take full responsibility for the content of the paper.\\ \\
\noindent\textbf{Acknowledgements.} Dutta acknowledges the Mizoram University for the Research Promotion Grant F.No.\ A.1-1/\allowbreak MZU(Acad)/\allowbreak 14/\allowbreak 25-26. Vanlalruatkimi and Ramdikpuia also acknowledge Mizoram University for the Research Fellowship, file No.\ 2-5/\allowbreak MZU(Acad)24/\allowbreak PF.\\

\noindent\textbf{Conflict of interest.} The authors declare that they have no conflict of interest.\\

\noindent\textbf{Data availability.} Data sharing is not applicable to this article, as no datasets were generated or analysed.


\begin{thebibliography}{99}

\bibitem{Beardon}
A. F. Beardon,
\newblock \emph{The Geometry of Discrete Groups},
\newblock Graduate Texts in Mathematics, vol.~91,
Springer-Verlag, New York, 1983.

\bibitem{CNS}
A. Cano, J. P. Navarrete and J. Seade,
\newblock \emph{Complex Kleinian Groups},
\newblock Progress in Mathematics, vol.~303, Birkh\"auser/Springer, Basel, 2013.

\bibitem{W}
W. Cao and J. R. Parker,
\newblock J{\o}rgensen's inequality and collars in $n$-dimensional quaternionic hyperbolic space,
\newblock \emph{Q. J. Math.} \textbf{62} (2011), no.~3, 523--543.

\bibitem{DuttaGongopadhyayMondal2023}
S. Dutta, K. Gongopadhyay and T. Lohan,
\newblock Limit sets of cyclic quaternionic Kleinian groups,
\newblock \emph{Geom. Dedicata} \textbf{217} (2023), Article 61.

\bibitem{DuttaGongopadhyayMondal2026a}
S. Dutta, K. Gongopadhyay and R. Mondal,
\newblock Kulkarni limit sets for cyclic quaternionic projective groups,
\newblock \emph{Linear Algebra Appl.} \textbf{742} (2026), 189--211.

\bibitem{DuttaGongopadhyayMondal2026b}
S. Dutta, K. Gongopadhyay and R. Mondal,
\newblock Classification of quaternionic projective transformations by equicontinuity regions,
\newblock \emph{Acta Math. Hungar.} (2026), DOI: 10.1007/s10474-026-01628-5.

\bibitem{GuichardWienhard}
O. Guichard and A. Wienhard,
\newblock Anosov representations: domains of discontinuity and applications,
\newblock \emph{Invent. Math.} \textbf{190} (2012), 357--438.

\bibitem{Hirsch}
M. W. Hirsch,
\newblock \emph{Differential Topology},
\newblock Graduate Texts in Mathematics, vol.~33,
Springer-Verlag, New York, 1976.

\bibitem{Husemoller}
D. Husemoller,
\newblock \emph{Fibre Bundles}, third edition,
\newblock Graduate Texts in Mathematics, vol.~20,
Springer-Verlag, New York, 1994.

\bibitem{KLP}
M. Kapovich, B. Leeb and J. Porti,
\newblock Dynamics on flag manifolds: domains of proper discontinuity and cocompactness,
\newblock \emph{Geom. Topol.} \textbf{22} (2018), 157--234.

\bibitem{IJ}
I. Kim and J. R. Parker,
\newblock Geometry of quaternionic hyperbolic manifolds,
\newblock \emph{Math. Proc. Cambridge Philos. Soc.} \textbf{135} (2003), no.~2, 291--320.

\bibitem{Kosinski}
A. A. Kosinski,
\newblock \emph{Differential Manifolds},
\newblock Pure and Applied Mathematics, vol.~138, Academic Press, Boston, 1993.

\bibitem{Kulkarni}
R. S. Kulkarni,
\newblock Groups with domains of discontinuity,
\newblock \emph{Math. Ann.} \textbf{237} (1978), 253--272.

\bibitem{Maskit}
B. Maskit,
\newblock \emph{Kleinian Groups},
\newblock Grundlehren der mathematischen Wissenschaften, vol.~287,
Springer-Verlag, Berlin, 1988.

\bibitem{Nori}
M. V. Nori,
\newblock The Schottky groups in higher dimensions,
\newblock in: \emph{The Lefschetz Centennial Conference, Part I (Mexico City, 1984)}, Contemp. Math. \textbf{58}, Amer. Math. Soc., Providence, RI, 1986, 195--197.

\bibitem{Palais}
R. S. Palais,
\newblock Extending diffeomorphisms,
\newblock \emph{Proc. Amer. Math. Soc.} \textbf{11} (1960), 274--277.

\bibitem{SeadeVerjovsky}
J. Seade and A. Verjovsky,
\newblock Complex Schottky groups,
\newblock \emph{Ast\'erisque} \textbf{287} (2003), 251--272.

\bibitem{Zhang}
F. Zhang,
\newblock Quaternions and matrices of quaternions,
\newblock \emph{Linear Algebra Appl.} \textbf{251} (1997), 21--57.

\end{thebibliography}
\end{document}